\documentclass[11pt,a4paper]{amsart}
\usepackage[margin=29mm]{geometry}
\usepackage{amsmath,amssymb,amsthm,mathtools}
\usepackage[expansion=false]{microtype}
\usepackage{booktabs,array,enumitem}
\usepackage{tikz}
\usetikzlibrary{calc,positioning}
\usepackage{xcolor}
\usepackage{amsaddr}
\definecolor{ink}{HTML}{243B4A}
\definecolor{accent}{HTML}{A44338}
\definecolor{softblue}{HTML}{E8F0F4}
\usepackage[colorlinks=true,linkcolor=ink,citecolor=ink,urlcolor=ink]{hyperref}
\newtheorem{theorem}{Theorem}[section]
\newtheorem{lemma}[theorem]{Lemma}
\newtheorem{proposition}[theorem]{Proposition}
\newtheorem{corollary}[theorem]{Corollary}
\theoremstyle{remark}

\newcommand{\F}{\mathbb F}
\newcommand{\T}{\mathcal T}
\newcommand{\rank}{\operatorname{rank}}

\newcommand{\doi}[1]{{\urlstyle{same}\href{https://doi.org/#1}{doi:\nolinkurl{#1}}}}
\setlist[enumerate]{label=\textup{(\roman*)},leftmargin=2em}
\allowdisplaybreaks[1]
\numberwithin{equation}{section}

\title{Triangles and colorings of odd-order 4-critical planar graphs}
\author{Zhou Guofei}
\address{School of Mathematics, Nanjing University, Nanjing 210093, China}
\email{gfzhou@nju.edu.cn}
\thanks{This project is  supported by the National Natural Science Foundation of China (No. 12271246). 
}

\date{}
\begin{document}
\begin{abstract}
We prove that a $4$-critical planar graph of odd order $n\ge7$ has at most
$n-3$ triangles, and construct two families attaining this bound at every
such order, with respectively one and three edges in no triangle. We show
that equality with exactly two such edges occurs precisely at the odd
orders $n\ge9$.
For every graph containing a triangle, the binary triangle--vertex kernel
parametrizes the three-colorings of the spanning subgraph formed by the
edges in triangles. For a $4$-critical plane graph that is not an odd wheel, the
nullity is $d=n-t$, and two small values of $d$ give additional structure.
In dimension two, the order is even and deleting the unique edge outside
all triangles leaves a uniquely three-colorable graph.  In dimension three the unused points
of the Fano plane index the coloring classes for either parity of $n$. We give exact edge and face-excess identities in terms of the cycle ranks
of the bichromatic subgraphs.
\end{abstract}
\maketitle
\section{Introduction}\label{sec:introduction}
All graphs are finite and undirected. Graphs are simple unless a plane dual
or a contraction is explicitly under consideration. A graph is
\emph{$4$-critical} if it has chromatic number four and every proper
subgraph is three-colorable. We write
\[
 n=|V(G)|,\qquad m=|E(G)|,\qquad t=t(G)=|\T(G)|,
\]
where $\T(G)$ is the set of triangles, counted as subgraphs, rather than
as specified faces. A \emph{plane graph} is a planar graph with a fixed
embedding; face counts include the unbounded face.

The problem of bounding triangles in critical graphs is part of the study
of complete subgraphs in color-critical graphs. Stiebitz
\cite{Stiebitz1987} proved $t(G)\le n$ for every $4$-critical graph.
Koester \cite{Koester1991} obtained $t(G)\le n-1$ for planar $4$-critical
graphs with $n\ge6$. Abbott and Zhou \cite{AbbottZhou1992} proved the
stronger bound $t(G)\le n-2$ whenever $G$ is not an odd wheel. Here an
\emph{odd wheel} is the join of one vertex and an odd cycle, including
$K_4$. In particular, every odd wheel has \emph{even} order.
For the broader clique-counting problem, see K\'ezdy and Snevily
\cite{KezdySnevily1997} and Gao and Ma \cite{GaoMa2023}. The latter proved
that, for $n>k\ge4$, an $n$-vertex $k$-critical graph satisfies
$t_{k-1}(G)\le n-k+3$, where $t_{k-1}$ counts copies of $K_{k-1}$.
For $k=4$ this gives $t(G)\le n-1$. 

Our first result uses odd order and planarity to improve the applicable
Abbott--Zhou bound by one.
\begin{theorem}\label{thm:main}
If $G$ is a $4$-critical planar graph of odd order $n\ge7$, then
\[
 t(G)\le n-3.
\]
For every odd $n\ge7$, equality is attained both with $2n-3$ edges and
exactly one edge belonging to no triangle, and with $2n-2$ edges and
exactly three such edges. Among these odd orders, equality with exactly
two edges belonging to no triangle is possible if and only if $n\ge9$.
At each such order there is an example with $2n-2$ edges.
\end{theorem}
Thus the relevant comparison, with the hypotheses made explicit, is
\[
\begin{array}{rll}
 t(G)\le n-1 &\quad&\text{Gao--Ma, the general bound at $k=4$},\\
 t(G)\le n-2 &&\text{Abbott--Zhou, excluding odd wheels},\\
 t(G)\le n-3 &&\text{Theorem~\ref{thm:main}, odd-order planar graphs}.
\end{array}
\]
The second line applies throughout the setting of
Theorem~\ref{thm:main}, because odd wheels have even order. At the lower
end, the Gr\"unbaum--Aksenov theorem asserts that every planar graph with
at most three triangles is three-colorable; see Borodin
\cite{Borodin1997} for a proof and Borodin et al.\ \cite{BorodinEtAl2014}
for the classification of planar $4$-critical graphs with four triangles.

Our proof uses the binary triangle--vertex incidence matrix $A$. Its row
independence is an instance of Abbott and Zhou's incidence theorem
\cite{AbbottZhou1992}; see also \cite{GaoMa2023}. We include a
short planar proof and establish full coordinate support of $K=\ker A$.
If $\dim K=2$, the kernel labels the vertices by the three nonzero
vectors of $\F_2^2$. Criticality then forces a fixed-point-free pairing of
the triangles, so $t=n-2$ and $n$ is even. The pairs also determine the
structure of $G$. Deleting its unique nontriangular edge $uv$ gives a
unique coloring up to permutation. The color class $X$ containing $u,v$
has $n/2$ vertices, and the other two colors induce a tree. Each pair of
triangles forms a diamond with both tips in $X$. Joining the tips of each
diamond gives a path on $X$ from $u$ to $v$
(Corollary~\ref{cor:diamonds}).

Let
\[
 E_0(G)=\{e\in E(G): e\text{ belongs to no triangle}\},
 \qquad R=(V(G),E(G)\setminus E_0(G)).
\]
We call the edges of $E_0(G)$ \emph{nontriangular edges}.
For a graph $J$, let $q(J)$ denote the number of proper three-colorings
up to a global permutation of the three colors. Graphs whose coloring
classes are counted below contain a triangle, so all these colorings use
all three colors. We set $q(J)=0$ if no such coloring exists.
Write $\kappa(J)$ for the number of connected components of $J$,
including isolated vertices.

\begin{theorem}\label{thm:main-colorings}
Let $G$ be a $4$-critical planar graph that is not an odd wheel, with
$t(G)>0$. Put $d=n-t(G)$ and let $c$ be the number of connected components
of $R$, including isolated vertices. Then $1\le c\le d-1$ and
\begin{equation}\label{eq:main-coloring-bound}
 |E_0(G)|\le \sum_{e\in E_0(G)}q(G-e)
 \le q(R)\le 2^{d-c-1}3^{c-1}\le3^{d-2}.
\end{equation}
In particular, if $R$ is connected, then $q(R)\le2^{d-2}$.
\end{theorem}
The underlying correspondence, proved in Section~\ref{sec:colorings},
identifies these coloring classes with codimension-two subspaces avoiding
the vertex labels. The component-sensitive estimate strengthens the
dimension-only bound and is sharp already among the equality examples
in this paper.

For $k=|E_0(G)|\ge1$, the last inequality in
\eqref{eq:main-coloring-bound} gives
\begin{equation}\label{eq:log-three-intro}
 t(G)\le n-2-\lceil\log_3 k\rceil.
\end{equation}
For odd-order graphs this is used together with Theorem~\ref{thm:main}.
When $k=1$, it gives only $n-2$ and is weaker than that theorem; when
$k=2$ or $3$, it gives the same bound $n-3$; and when $k\ge4$, it gives
at least the stronger bound $n-4$. If $R$ is connected, the improvement is
\begin{equation}\label{eq:log-two-intro}
 t(G)\le n-2-\lceil\log_2 k\rceil,
\end{equation}
which already gives $n-4$ when $k\ge3$. These are necessary bounds;
they do not assert attainability for every value of $k$.

\begin{theorem}\label{thm:main-fano}
Let $G$ be a $4$-critical planar graph that is not an odd wheel, and
suppose $t(G)=n-3$. Then $\dim K=3$. Choose a basis of $K$ and let $\psi:V(G)\to\F_2^3\setminus\{0\}$ be the
vertex-evaluation map, with $S=\psi(V(G))$. Then
\begin{enumerate}
\item $q(R)=7-|S|$ and $|E_0(G)|\le3$;
\item if $|E_0(G)|\ge2$, then $q(R)=|E_0(G)|$ and
      $q(G-e)=1$ for every $e\in E_0(G)$;
\item if $E_0(G)=\{uv\}$, then $q(G-uv)\in\{1,2\}$, and the value
      two implies $\psi(u)=\psi(v)$;
\item if $|E_0(G)|=3$, these edges form the star of a degree-three
      vertex $v$, and $G-v$ is uniquely three-colorable.
\end{enumerate}
\end{theorem}
For odd $n\ge7$, the hypothesis $t=n-3$ is precisely equality in
Theorem~\ref{thm:main}. The families $J_n$ and $Q_n$ realize one and
three nontriangular edges at every such order, and $P_n$ realizes two at
each odd $n\ge9$. To construct $P_{n+2}$ and $Q_{n+2}$, we replace a
facial triangle whose chosen edge belongs to no other triangle by a
three-triangle fan. Restriction to the old vertices identifies the two
triangle kernels. The new vertices repeat old evaluation labels, so the
expansion preserves $q(R)$ while increasing both $n$ and $t$ by two
(Lemma~\ref{lem:facial-extension}).

Finally, for a plane embedding define the \emph{face excess}
\[
 \beta(G)=\sum_{F:\,|F|\ge5}(|F|-4).
\]
The identity $2m=4n-8+t-\beta$, together with Theorem~\ref{thm:main},
gives $m\le(5n-11)/2$. This numerical bound is already a consequence of
Koester's estimate $m\le5(n-2)/2$ and integrality
\cite{Koester1991}; it also follows from Dvo\v r\'ak and Norin
\cite{DvorakNorin2025} by plane duality. Our conclusions concern the
triangle, coloring, and face structure at equality. The asymptotic
maximum ratio $m/n$ is $5/2$ by Dvo\v r\'ak and Feghali
\cite{DvorakFeghali2024}. The exact edge maximum and its parity, as
considered by Yao and Zhou \cite{YaoZhou2017}, are distinct from the
triangle maximum determined here.

Section~\ref{sec:colorings} develops the correspondence for general graphs.
Section~\ref{sec:preliminaries} brings in criticality and plane embeddings.
Section~\ref{sec:triangle-bound} treats dimension two and proves the odd-order
bound. Section~\ref{sec:fano} studies dimension three and the equality
constructions. Section~\ref{sec:edge-counts} gives the edge and face identities.

\section{Colorings encoded by the triangle kernel}\label{sec:colorings}

Let $G$ be a finite simple graph with at least one triangle. Keep the
spanning subgraph $R$ and coloring count $q$ defined in the introduction.
For $T\in\T(G)$ let $a_T\in\F_2^{V(G)}$ be its vertex-incidence
vector. Set
\[
 A=(a_T)_{T\in\T(G)},\qquad
 K=\ker_{\F_2}A
 =\left\{z:\sum_{v\in V(T)}z(v)=0\text{ for every }T\in\T(G)\right\}.
\]
Put $d=\dim K=n-\rank A$. Choose a basis $p_1,\ldots,p_d$ of $K$ and set
\[
 \psi(v)=(p_1(v),\ldots,p_d(v)),\qquad S=\psi(V(G))\subseteq\F_2^d.
\]
The labels span $\F_2^d$, since a functional vanishing on every label
gives a dependence among the basis vectors. A basis change applies an
invertible linear map to all labels. We say $K$ has \emph{full coordinate
support} when $0\notin S$. Under this condition the three labels of each
triangle are distinct and sum to zero. In particular $d\ge2$ and
$|S|\ge d+1$, since $S$ spans and contains a dependent triple.

\begin{theorem}\label{thm:correspondence}
The proper three-colorings of $R$, up to global permutation of the
colors, correspond bijectively to the codimension-two subspaces
$W\le\F_2^d$ satisfying $W\cap S=\varnothing$. If $0\in S$, then $q(R)=0$. Under full coordinate support, $q(R)\le3^{d-2}$.
\end{theorem}

\begin{proof}
Encode a proper three-coloring $c$ of $R$ by the nonzero vectors of
$\F_2^2$. All triangles of $G$ lie in $R$, and the three color vectors
on each triangle sum to zero. Hence both coordinate functions of $c$
belong to $K$, and
\[
 c=\pi\circ\psi
\]
for a linear map $\pi:\F_2^d\to\F_2^2$. A triangle uses all three
colors, so $\pi$ has rank two. Since every vertex color is nonzero,
$\ker\pi\cap S=\varnothing$.

Conversely, let $W$ be a codimension-two subspace disjoint from $S$,
and choose a surjection $\pi:\F_2^d\to\F_2^2$ with kernel $W$.
All vertex images are nonzero. For $xy\in E(R)$, choose a triangle
$xyz$ containing this edge. Then
\[
 \psi(x)+\psi(y)=\psi(z)\notin W,
\]
so $\pi\psi(x)\ne\pi\psi(y)$. Thus $\pi\circ\psi$ properly colors
$R$. Two surjections with the same kernel differ by an invertible map
of $\F_2^2$, which permutes its three nonzero vectors. Conversely, if
two resulting colorings differ by a global color permutation, the
corresponding maps agree after that permutation on the spanning set
$S$, and therefore have the same kernel. This proves the bijection.

If $0\in S$, no subspace avoids $S$. Otherwise the labels of any two
vertices of a triangle are independent.
Fix a triangle $xyz$ and normalize the colors on its vertices. Extend
$\psi(x),\psi(y)$ to a basis using $d-2$ further elements of $S$.
A normalized map $\pi$ is determined by its values on this basis.
The first two values are fixed, and each remaining value has at most
three choices. Hence $q(R)\le3^{d-2}$.
\end{proof}

There is a coding-theoretic interpretation of Theorem~\ref{thm:correspondence}.
The labels $\psi(v)$ are the columns of a generator matrix of the binary
code $K$. A pair of codewords has support union $V(G)$ precisely when the
common kernel of the corresponding linear functionals avoids every column.
This is the support condition in the Crapo--Rota critical theorem
\cite{Shiromoto2014}. Here such a pair is
independent, since a dependent covering pair would require the all-one
word, which violates every triangle equation. Its span is a two-dimensional
subcode with six ordered bases. The graph-specific step is that the three
nonzero column images on each triangle sum to zero and hence are distinct.
Thus each covering pair gives a proper coloring of $R$, and changing the
basis of the subcode permutes the three colors.

The number of components of $R$ gives a stronger estimate. Isolated
vertices are included in this count; they represent vertices belonging
to no triangle of $G$.

\begin{theorem}\label{thm:component-bound}
Assume $K$ has full coordinate support.
Let $c$ be the number of components of $R$. Then $d\ge c+1$ and
\begin{equation}\label{eq:component-bound}
 q(R)\le2^{d-c-1}3^{c-1}\le3^{d-2}.
\end{equation}
Equality $q(R)=3^{d-2}$ holds if and only if $R$ consists of a
uniquely three-colorable graph together with exactly $d-2$ isolated
vertices. In particular, if $R$ is connected, then
\begin{equation}\label{eq:connected-bound}
 q(R)\le2^{d-2}.
\end{equation}
\end{theorem}

\begin{proof}
Write the components as $R_1,\ldots,R_h$ together with $s$ isolated
vertices, where every $R_i$ has an edge. Thus $c=h+s$ and $h\ge1$.
Every edge of $R_i$ belongs to a triangle. The triangle matrix is
block diagonal with respect to these components; if $d_i$ is the
nullity of its block on $R_i$, then
\[
 d=s+\sum_{i=1}^h d_i.
\]
The component kernels inherit full coordinate support. The labels of
any triangle span a two-dimensional space, so $d_i\ge2$.
Consequently $d\ge s+2h\ge c+1$.

We claim that $q(R_i)\le2^{d_i-2}$. Use the component's own kernel
and evaluation labels. Since $R_i$ is connected and all its edges
belong to triangles, its triangles can be ordered so that each after
the first shares a vertex with the union of its predecessors.
Normalize the coloring on the first triangle; its labels span a
two-dimensional space. At a subsequent triangle, one label lies in
the span already considered. The sum of all three labels is zero,
so this triangle increases the span dimension by at most one. If the
dimension increases, the known nonzero color on the shared label
leaves at most two choices for the color of a new independent label:
it must be nonzero and different from the known color. The third
color is then forced. If the dimension does not increase, no choice
is added. At the end all labels have been considered and their span
has dimension $d_i$. There have been exactly $d_i-2$ increases,
which proves the claim.

Each nontrivial component contains a triangle, so its number of
labeled colorings is $6q(R_i)$. Each isolated vertex has three
choices. Dividing the product by six for the global color permutation
gives
\[
 q(R)=6^{h-1}3^s\prod_{i=1}^h q(R_i)
 \le6^{h-1}3^s2^{\sum_i(d_i-2)}
 =2^{d-c-1}3^{c-1}.
\]
The ratio of this last bound to $3^{d-2}$ is
$(2/3)^{d-c-1}\le1$.

If $q(R)=3^{d-2}$, then $d=c+1$. The inequalities
$d\ge c+h$ and $h\ge1$ force $h=1$, $d_1=2$, and $s=d-2$.
The nontrivial component has one coloring class by the proved bound
and the assumed equality. Conversely, a uniquely three-colorable
component and $d-2$ isolated vertices have exactly $3^{d-2}$ coloring
classes.
\end{proof}

\section{Plane structure and the triangle kernel}\label{sec:preliminaries}
For a graph without isolated vertices, $4$-criticality is equivalent to
non-three-colorability together with three-colorability of $G-e$ for
every edge $e$. Every proper subgraph then lies in some $G-e$, and a
three-coloring of $G-e$ extends to a four-coloring of $G$ by recoloring
one endpoint of $e$. We use this criterion for the constructions.
Also, for a $4$-critical graph and $uv\in E(G)$, every three-coloring
of $G-uv$ assigns the same color to $u$ and $v$.

\begin{lemma}\label{lem:structure}
A $4$-critical graph is $2$-connected, has minimum degree at least three,
and has no edge cut of size at most two. In every plane embedding of a
$4$-critical planar graph, each triangle bounds exactly one face.
Consequently, each edge belongs to at most two triangles.
\end{lemma}
\begin{proof}
A disconnected graph could be colored componentwise. If $v$ were a
cutvertex, color the proper subgraphs formed by $v$ and the components
of $G-v$, and permute their colors to agree at $v$. If $d(v)\le2$, a
three-coloring of $G-v$ extends to $v$. Each possibility contradicts
criticality.

If a nontrivial vertex partition had at most two crossing edges, color
the two induced subgraphs separately. Among the six permutations of the
three colors on one side, each crossing edge forbids exactly two. At
least one permutation therefore makes all crossing edges proper,
again a contradiction.

If a triangle had vertices strictly on both sides, its two closed sides
would be proper three-colorable subgraphs. Their colorings could be
matched on the common triangle and combined. Hence one side is empty
and is a face. Both sides cannot be empty, since the graph is connected
and has at least four vertices. Each edge has two face sides, so it lies
in at most two triangles.
\end{proof}

Facial boundaries are cycles by $2$-connectedness. If $f$ is the number
of faces, then
\[
 2m=3t+4(f-t)+\beta=4f-t+\beta,\qquad f=m-n+2.
\]
Thus
\begin{equation}\label{eq:euler}
 2m=4n-8+t-\beta.
\end{equation}

The next lemmas do not require odd order. Throughout the remainder of
this section, let $G$ be a $4$-critical plane graph that is not an odd
wheel.

\begin{lemma}\label{lem:nontriangular-face}
Every vertex of $G$ is incident with a nontriangular face.
\end{lemma}
\begin{proof}
Suppose all faces at a vertex $v$ are triangular, and list its distinct
neighbors $v_1,\ldots,v_s$ in cyclic order. The rim cycle
$v_1\cdots v_sv_1$ and the spokes at $v$ form a wheel subgraph. If $s$
is odd, this subgraph is four-chromatic, so criticality makes it all of
$G$, contrary to the hypothesis. If $s$ is even, delete a rim edge
$xy$ and three-color $G-xy$. All rim vertices avoid the color of $v$,
and the remaining rim path alternates the other two colors. It has
$s-1$ edges, an odd number, so $x$ and $y$ have different colors.
Restoring $xy$ would color $G$, a contradiction.
\end{proof}

\begin{lemma}\label{lem:rank}
The rows of $A$ are linearly independent. Hence
\[
 \rank A=t(G),\qquad \dim K=n-t(G).
\]
\end{lemma}
This is the planar case of the independence result of Abbott and Zhou
\cite{AbbottZhou1992}; see \cite[Lemma~4]{GaoMa2023}. The following
proof uses only the plane structure above.
\begin{proof}
Suppose a nonempty family $\mathcal U\subseteq\T(G)$ satisfies
$\sum_{T\in\mathcal U}a_T=0$. By
Lemma~\ref{lem:nontriangular-face}, the corresponding triangular faces
are a nonempty proper subset of all faces. The plane dual is connected,
so some edge $xy$ separates a selected triangular face $xyz$ from an
unselected face. This is the only selected triangle containing $xy$.

Three-color $G-xy$ with the nonzero vectors of $\F_2^2$. Criticality
gives $c(x)=c(y)$, so the color-vector sum on $xyz$ is $c(z)\ne0$.
Every other selected triangle survives and has sum zero. Pairing the
row relation with both coordinate functions of $c$ gives
\[
 0=\sum_{T\in\mathcal U}\sum_{v\in V(T)}c(v)=c(z)\ne0,
\]
a contradiction.
\end{proof}

\begin{lemma}\label{lem:support}
For every $v\in V(G)$ there is a vector $z\in K$ with $z(v)=1$.
\end{lemma}
\begin{proof}
Choose an edge $vx$ on the boundary of a nontriangular face at $v$.
It lies in at most one triangle. If it lies in none, three-color
$G-vx$ and let $z$ indicate the union of the color class of $v$ and
one other color class. Every triangle has exactly two vertices in this
union, so $z\in K$ and $z(v)=1$.

Otherwise let $vxw$ be its unique triangle. In a three-coloring of
$G-vx$, the vertices $v,x$ have the same color, different from that of
$w$. Let $z$ be zero on the color class of $w$ and one on the other
two classes. On $vxw$ its entries are $(1,1,0)$; every other triangle
has exactly two entries equal to one. Thus again $z\in K$ and $z(v)=1$.
\end{proof}

\subsection{Bounds from criticality}
For the rest of this section assume $t(G)>0$. By Lemmas~\ref{lem:rank}
and~\ref{lem:support}, the results of Section~\ref{sec:colorings} apply
with full support and $d=n-t(G)$. Criticality supplies the additional chain
\begin{equation}\label{eq:coloring-chain}
 |E_0(G)|\le\sum_{e\in E_0(G)}q(G-e)\le q(R).
\end{equation}
For each $e\in E_0(G)$, the coloring classes of $G-e$ form a subset
of those of $R$. These subsets are pairwise disjoint: a coloring of
$G-e$ identifies the endpoints of $e$, by criticality, and separates
the endpoints of every other edge of $G$. It cannot also color $G-f$
when $f\ne e$. Finally, criticality gives $q(G-e)\ge1$.
 This proves Theorem~\ref{thm:main-colorings}.

\begin{corollary}\label{cor:log-bounds}
If $k=|E_0(G)|\ge1$, then
\[
 t(G)\le n-2-\lceil\log_3 k\rceil.
\]
If, in addition, $R$ is connected, then
\[
 t(G)\le n-2-\lceil\log_2 k\rceil.
\]
\end{corollary}

\begin{proof}
Combine $k\le q(R)$ with the respective coloring bounds and use
$d=n-t(G)$.
\end{proof}

These inequalities are necessary bounds. They do not assert that
every admissible value of $k$ is attained. For odd-order graphs they
are used together with the sharper unconditional bound $t(G)\le n-3$.

\subsection{Difference labels and incidence certificates}

For $e=uv\in E_0(G)$, put $\delta_e=\psi(u)+\psi(v)$.
Criticality forces $\delta_e$ into the kernel of the quotient map
associated with every coloring of $G-e$.

\begin{proposition}[Distinct difference labels]\label{prop:difference-labels}
If $k=|E_0(G)|\ge2$, the vectors $\delta_e$, $e\in E_0(G)$,
are nonzero, pairwise distinct, and outside $S$. Consequently,
\begin{equation}\label{eq:difference-bound}
 k\le 2^d-1-|S|\le2^d-d-2,
\end{equation}
and hence
\[
 k\le\min\{2^{d-c-1}3^{c-1},\,2^d-1-|S|\}
 \le\min\{3^{d-2},\,2^d-d-2\}.
\]
\end{proposition}

\begin{proof}
If $\delta_e=0$, every coloring factoring through $\psi$ identifies
the endpoints of $e$. Taking a coloring of $G-f$ for a different
$f\in E_0(G)$ contradicts the presence of $e$ in that graph.
Thus $\delta_e\ne0$. A coloring of $G-e$ has a quotient kernel
containing $\delta_e$ and disjoint from $S$, so $\delta_e\notin S$.
If $\delta_e=\delta_f$ for distinct $e,f$, any coloring of $G-e$
would also identify the endpoints of the still-present edge $f$.
This is impossible. The counting bounds follow, using $|S|\ge d+1$
and Theorem~\ref{thm:component-bound}.
\end{proof}

For $k\ge2$ write $s=|S|$ and $B=2^{d-c-1}3^{c-1}$. The difference-label
bound improves on the component count precisely when $s>2^d-1-B$,
with a tie at equality. Equivalently it requires $2^d\ge k+s+1$.
If only $d$ is known, compare $2^d-d-2$ with $3^{d-2}$. At $d=2$
the former excludes $k\ge2$. For $d=3,4$ the pairs of bounds are
$(3,3)$ and $(10,9)$, respectively. From $d=5$ onward the
difference-label bound is strictly smaller: at $d=5$ the pair is
$(25,27)$, and $2^{d+1}-(d+1)-2<3(2^d-d-2)$ for $d\ge5$.
For connected $R$ the situation changes. For all $d\ge3$,
$2^{d-2}<2^d-d-2$, so the connected logarithmic estimate is stronger
when only $d$ is available. A measured value of $s$ can still improve it
by the threshold above with $c=1$.

Equal endpoint labels instead give an exact certificate in the row
space of the triangle matrix. This conclusion does not require
triangle equality or odd order.

\begin{theorem}\label{thm:certificate-general}
Suppose $uv\in E(G)$ and $\psi(u)=\psi(v)$. Then
$E_0(G)=\{uv\}$. There is a unique subset $\mathcal U\subseteq\T(G)$
such that
\begin{equation}\label{eq:certificate-general}
 \sum_{T\in\mathcal U}a_T=\mathbf e_u+\mathbf e_v
 \qquad\text{in }\F_2^{V(G)},
\end{equation}
where $\mathbf e_x$ is the unit vector at $x$. The set $\mathcal U$
has even cardinality and covers every edge of $G-uv$ by its triangles.
In particular, every edge of a triangle outside $\mathcal U$ also
lies in a triangle of $\mathcal U$, and no two triangles outside
$\mathcal U$ share an edge.
\end{theorem}

\begin{proof}
An edge whose endpoints have equal labels cannot belong to a triangle,
so $uv\in E_0(G)$. If another edge $f$ belonged to $E_0(G)$, a
coloring of $G-f$ would factor through $\psi$ and identify $u,v$,
contrary to the presence of $uv$. Thus $E_0(G)=\{uv\}$.

Equality of the labels means that $z(u)=z(v)$ for all $z\in K$.
Therefore
\[
 \mathbf e_u+\mathbf e_v\in K^\perp=\operatorname{rowspan}A.
\]
Lemma~\ref{lem:rank} makes its expression as a sum of distinct
triangle rows unique. Summing coordinates in
\eqref{eq:certificate-general} yields $3|\mathcal U|=0$ in
$\F_2$, so $|\mathcal U|$ is even.

Suppose an edge $f\in E(G-uv)$ belonged to no selected triangle,
and take a three-coloring of $G-f$ with colors in
$\F_2^2\setminus\{0\}$. Every selected triangle survives and has
color-vector sum zero. Applying the two color-coordinate functions
to \eqref{eq:certificate-general} gives $c(u)+c(v)=0$, although
$uv$ is still present. This contradiction proves edge coverage.
The final assertions follow from Lemma~\ref{lem:structure}, since
an edge belongs to at most two triangles.
\end{proof}

Equation~\eqref{eq:certificate-general} is a parity identity for
vertex incidences. The coverage assertion concerns membership in at
least one selected triangle; it does not assert odd edge incidence.
Neither assertion alone is claimed to characterize criticality.

\begin{corollary}\label{cor:dual-certificate}
In the setting of Theorem~\ref{thm:certificate-general}, mark in $G^*$
the vertices corresponding to the selected triangular faces. The dual
subgraph induced by the unmarked vertices has exactly one edge, $(uv)^*$.
Consequently each face of length $\ell\ge4$ has $\ell$ marked neighbors,
except for the two faces incident with $uv$, which have $\ell-1$.
If $r=|\mathcal U|$, the number of edges joining two marked dual vertices
is $3r-m+1$. On the dual face corresponding to $x\in V(G)$, the number
of marked boundary vertices is odd exactly when $x\in\{u,v\}$.
\end{corollary}
\begin{proof}
Every primal edge different from $uv$ has a selected triangle on at least
one side. Neither side of $uv$ is triangular. The dual has no loops or
parallel edges by Lemma~\ref{lem:structure} and plane cut--cycle duality,
so these incidences count distinct neighbors. Summing the degrees of the
marked vertices counts the $m-1$ covered dual edges once and the edges
with both ends marked once more. The final assertion reads the vertex
coordinates of~\eqref{eq:certificate-general} around the corresponding
dual faces.
\end{proof}

\section{The sharp triangle bound}\label{sec:triangle-bound}
\subsection{The even-order structure in dimension two}
\begin{theorem}\label{thm:dimension-two}
Let $G$ be a $4$-critical plane graph other than an odd wheel. If
$d=2$, or equivalently $t(G)=n-2$, then $n$ is even and $E_0(G)$
consists of a single edge $uv$. The graph $H=G-uv$ is uniquely
three-colorable. In its unique coloring, each bichromatic subgraph is
connected. If $C$ denotes the sum of their cycle ranks, then
\[
 m=2n-2+C,\qquad \beta(G)+2C=n-6.
\]
The endpoints $u,v$ have equal evaluation labels, and the certificate
and dual conclusions of Theorem~\ref{thm:certificate-general} and
Corollary~\ref{cor:dual-certificate} apply to $uv$.
\end{theorem}
\begin{proof}
Here $t=n-2>0$. Full support makes $W=\{0\}$ the unique admissible
quotient kernel. Thus $q(R)=1$. Since $G$ is four-chromatic, at least
one edge lies outside $R$. Equation~\eqref{eq:coloring-chain} forces
exactly one such edge $uv$, with $q(G-uv)=1$. The evaluation map
itself colors $R$, identifying $u,v$, as required for the certificate.
Choose the coordinates $p,q$ so that $\psi(u)=\psi(v)=(1,0)$.

Consider any triangle $wxy$ with labels
\[
 \psi(w)=(1,0),\qquad \psi(x)=(0,1),\qquad \psi(y)=(1,1).
\]
We claim that $xy$ belongs to two triangles. Otherwise, three-color
$G-xy$ and let $z$ be zero on the color class of $w$ and one on the
other two classes. As in Lemma~\ref{lem:support}, $z\in K$.
Writing $z=\alpha p+\gamma q$ and evaluating at $w,x$ gives
$\alpha=0$ and $\gamma=1$, so $z=q$. But $q(u)=q(v)=0$, forcing
both ends of the still-present edge $uv$ to have the color of $w$.
This contradiction proves the claim.

Each triangle has exactly one edge with endpoint labels $(0,1)$ and
$(1,1)$. Pair it with the other triangle containing that edge.
Lemma~\ref{lem:structure} makes this a fixed-point-free involution of
$\T(G)$. Hence $t(G)$ is even, and
Lemma~\ref{lem:rank} gives $n=t+2$, also even. By the Kempe interchange
argument of Lemma~\ref{lem:kempe}, the three bichromatic subgraphs of
$H$ are connected. Summing their cycle ranks counts each of the $m-1$
edges once and each vertex twice, so $C=(m-1)-2n+3$.
Substituting this into~\eqref{eq:euler} with $t=n-2$ gives the second
identity.
\end{proof}

\begin{corollary}\label{cor:diamonds}
In Theorem~\ref{thm:dimension-two}, the color class $X$ of $u,v$ has
exactly $n/2$ vertices, and $H-X$ is a tree. The triangles come in
pairs forming diamonds ($K_4$ minus an edge). The two nonadjacent
vertices of each diamond belong to $X$. Joining these two vertices for
each pair gives a path on $X$ from $u$ to $v$.
\end{corollary}
\begin{proof}
Each edge of $H-X$ lies in a triangle and pairs exactly two triangles,
by the involution in the proof of Theorem~\ref{thm:dimension-two}.
Hence $H-X$ has $(n-2)/2$ edges. Bichromatic connectivity gives
$(n-2)/2\ge n-|X|-1$, or $|X|\ge n/2$. Each vertex of
$X\setminus\{u,v\}$ has at least three incident edges, all in
triangles, and must therefore occur in at least two triangles. Each of
$u,v$ occurs in at least one. Counting the vertices of $X$ on all
triangles gives $n-2\ge2|X|-2$. Both inequalities are equalities,
so $H-X$ is a tree. In the auxiliary multigraph on $X$ joining the tips
of each diamond, $u,v$ have degree one and the other vertices degree
two. Thus there is a path from $u$ to $v$. The diamonds along this path
force their successive tips to have equal colors in every three-coloring.
Together with $uv$ they form a non-three-colorable subgraph, which by
criticality must be all of $G$. In particular every tip lies on the path.
\end{proof}

Diamonds also occur in the classification of plane $4$-critical graphs
with exactly four triangles by Borodin et al.\ \cite{BorodinEtAl2014},
where diamond expansion is a construction step. Here the equality
$t=n-2$ forces every triangle into a diamond and determines the auxiliary
path through the tip class. Section~\ref{sec:fano} describes how the fan
insertion of Lemma~\ref{lem:facial-extension} acts on that path.

\begin{corollary}\label{prop:parity}
For a $4$-critical plane graph of odd order $n\ge7$, the triangle kernel
has dimension at least three.
\end{corollary}
\begin{proof}
An odd-order graph is not an odd wheel, so the preceding lemmas apply.
If $t(G)=0$, then $K=\F_2^{V(G)}$ and the assertion is immediate.
Assume $t(G)>0$. Lemma~\ref{lem:support} excludes dimension zero.
In dimension one, it would force the unique nonzero kernel vector to
be the all-one vector, whose scalar product with a triangle row is
$3=1$ in $\F_2$. Thus $\dim K\ge2$.

Theorem~\ref{thm:dimension-two} excludes dimension two at odd order.
\end{proof}
By Lemma~\ref{lem:rank}, this proves $t(G)=n-\dim K\le n-3$.

\subsection{Equality at every odd order}
We use Haj\'os composition \cite{Hajos1961}, recording the details needed
for criticality, planarity, and the exact counts.

\begin{lemma}[Haj\'os composition]\label{lem:hajos}
Let $G_1,G_2$ be vertex-disjoint $4$-critical graphs and choose
$x_i y_i\in E(G_i)$ for $i=1,2$. Delete these edges, identify $x_1,x_2$
to a vertex $x$, and add $y_1y_2$. The resulting graph $J$ is
$4$-critical. If both $G_i$ are planar, then $J$ is planar. Moreover,
\[
 |V(J)|=|V(G_1)|+|V(G_2)|-1,\qquad
 |E(J)|=|E(G_1)|+|E(G_2)|-1.
\]
\end{lemma}
\begin{proof}
A three-coloring of $J$ would restrict to colorings of $G_i-x_i y_i$,
which assign $x_i,y_i$ the same color. Both $y_1,y_2$ would therefore
have the color of $x$, contradicting the new edge.

To color $J-y_1y_2$, color the two edge-deleted pieces and match their
colors at $x$. If a surviving edge $f$ of $G_1$ is deleted, color
$G_1-f$; here $x_1,y_1$ have different colors. Color $G_2-x_2y_2$,
matching its common color at $x_2,y_2$ with that at $x_1$. The resulting
coloring also makes $y_1y_2$ proper. The other case is symmetric.
The graph has no isolated vertices, so the edge-deletion criterion
proves criticality.

For planarity, choose embeddings with the selected edges on the outer
faces. After deleting these edges, put the two drawings in disks that
meet only at $x$. The exposed vertices $y_1,y_2$ are on a common outer
face, through which the new edge can be drawn. The counting identities
follow directly from the construction.
\end{proof}

\begin{proposition}\label{prop:sharp-family}
For every odd $n\ge7$ there is a $4$-critical planar graph $J_n$ with
\[
 |V(J_n)|=n,\quad |E(J_n)|=2n-3,\quad t(J_n)=n-3,\quad |E_0(J_n)|=1.
\]
If $E_0(J_n)=\{e\}$, then $J_n-e$ is connected,
$q(J_n-e)=2$, and $\beta(J_n)=n-5$.
\end{proposition}
\begin{proof}
Put $r=n-4$, an odd integer at least three, and let $W_r$ be the wheel
with an $r$-cycle as rim. This wheel is $4$-critical: the rim cannot be
two-colored; deleting a rim edge permits the remaining rim path to
alternate two colors; and after deleting a spoke, its rim endpoint can
take the hub color while the remaining rim path alternates the other
two colors.

Compose $W_r$ with $K_4$ using a rim edge of $W_r$ and any edge of
$K_4$. By Lemma~\ref{lem:hajos}, the resulting $J_n$ is planar and
$4$-critical, with
\[
 |V(J_n)|=(r+1)+4-1=n,\qquad |E(J_n)|=2r+6-1=2n-3.
\]
For $r\ge5$, the wheel has $r$ triangles and its deleted rim edge lies
in one. The deleted edge of $K_4$ lies in two of its four triangles.
No triangle uses the new edge $e=y_1y_2$: its only possible common
neighbor across the pieces is $x$, and both $xy_1,xy_2$ were deleted.
No other triangle meets both pieces. Thus
$t(J_n)=(r-1)+(4-2)=r+1=n-3$.
When $r=3$, both pieces are $K_4$ and each contributes two surviving
triangles, again giving $t(J_7)=4$.

Every surviving edge of each piece lies in a surviving triangle.
For $r\ge5$, each remaining rim edge still has its triangle, and an
endpoint spoke of the deleted rim edge lies in the triangle on the
other adjacent rim edge. The assertion for $K_4$ minus an edge is
immediate. Hence $e$ is the sole nontriangular edge. The two
edge-deleted pieces are connected and share $x$, so $J_n-e$ is connected.

Each edge-deleted piece has a unique three-coloring class. In the wheel,
the hub has one color and the remaining rim path alternates the other
two. In $K_4$ minus an edge, its two triangles force the coloring.
The ends of the deleted edge have the same color in either piece.
After matching at $x$, there are exactly two relative identifications
of the remaining two colors, modulo a common permutation. They are
inequivalent, since a surviving triangle of the first piece fixes a
global permutation completely. Thus $q(J_n-e)=2$. Equation~\eqref{eq:euler}
now yields $\beta(J_n)=n-5$.
\end{proof}
This proves the first sharpness assertion of Theorem~\ref{thm:main};
the other two families are constructed in Propositions~\ref{prop:two-edge-family}
and~\ref{prop:three-edge-family}.
The member $J_7$ is
the Haj\'os join of two copies of $K_4$ and belongs to the four-triangle
class studied in \cite{BorodinEtAl2014}.

\section{The Fano plane in dimension three}\label{sec:fano}
For the structural results through Table~\ref{tab:alternatives}, let $G$
be a $4$-critical plane graph that is not an odd wheel, with $t(G)=n-3$.
By Lemmas~\ref{lem:rank} and~\ref{lem:support}, the kernel has dimension
three and full coordinate support for either parity of $n$. The nonzero vectors of
$\F_2^3$ are the seven points of the Fano plane, whose lines are the
triples $\{a,b,a+b\}$ of distinct nonzero vectors. As $S$ spans
$\F_2^3$ and contains a line, $|S|\ge4$.

The codimension-two vector subspaces are $\langle w\rangle=\{0,w\}$,
where $w\ne0$. These one-dimensional vector subspaces correspond to
\emph{points}, not lines, of the Fano plane. By
Theorem~\ref{thm:correspondence}, the coloring classes of $R$ are
therefore indexed by its unused points:
\begin{equation}\label{eq:fano-colorings}
 q(R)=7-|S|.
\end{equation}
Since each nontriangular edge requires its own coloring class,
$|E_0(G)|\le q(R)\le3$.

\subsection{Nontriangular edges and the unused points}
For $e=uv\in E_0(G)$ retain the notation
$\delta_e=\psi(u)+\psi(v)$. For an unused point $w$, let $c_w$ be the
corresponding coloring class of $R$. Its monochromatic edges in $G$
are exactly
\begin{equation}\label{eq:bad-edges}
 D_w=\{e\in E_0(G):\delta_e\in\{0,w\}\}.
\end{equation}
The set $D_w$ is nonempty because $G$ is not three-colorable.
Also, $c_w$ colors $G-e$ precisely when $D_w=\{e\}$.

\begin{proposition}\label{prop:unused-points}
If $k=|E_0(G)|\ge2$, then
\[
 \{\delta_e:e\in E_0(G)\}=(\F_2^3\setminus\{0\})\setminus S.
\]
The vectors $\delta_e$ are nonzero and pairwise distinct.
Consequently, $q(R)=k$ and $q(G-e)=1$ for each $e\in E_0(G)$.
\end{proposition}
\begin{proof}
By Proposition~\ref{prop:difference-labels}, the difference labels are
nonzero, distinct, and outside $S$. In a coloring of $G-e$, the
quotient kernel contains $\delta_e$ and is one-dimensional. It must
therefore be $\langle\delta_e\rangle$, determining a unique coloring
class. If an unused point $w$ were different from every $\delta_e$,
then $D_w$ would be empty, contradicting non-three-colorability of
$G$. This proves the equality of sets and both counting assertions.
\end{proof}

\begin{figure}[htbp]
\centering
\begin{tikzpicture}[scale=.90,line cap=round,line join=round,
 used/.style={circle,fill=ink,draw=ink,inner sep=2.5pt},
 unused/.style={circle,fill=white,draw=ink,dashed,line width=.8pt,inner sep=3pt},
 every node/.style={font=\small}]
\coordinate (A) at (0,2.8);
\coordinate (B) at (-2.4249,-1.4);
\coordinate (C) at (2.4249,-1.4);
\coordinate (AB) at (-1.21245,.7);
\coordinate (AC) at (1.21245,.7);
\coordinate (BC) at (0,-1.4);
\coordinate (ABC) at (0,0);
% The seven lines: three sides, three medians, and the midpoint circle.
\draw[ink!42,line width=.65pt] (B)--(C) (A)--(BC) (B)--(AC) (C)--(AB);
\draw[ink!42,line width=.65pt] (0,0) circle[radius=1.4];
\draw[accent,line width=1.55pt] (A)--(B) (A)--(C);
\foreach \P in {A,B,C,AB,AC}{\node[used] at (\P) {};}
\foreach \P in {BC,ABC}{\node[unused] at (\P) {};}
\node[above=5pt] at (A) {$a=100$};
\node[below left=4pt] at (B) {$b=010$};
\node[below right=4pt] at (C) {$c=001$};
\node[left=6pt] at (AB) {$a+b=110$};
\node[right=6pt] at (AC) {$a+c=101$};
\node[below=5pt] at (BC) {$b+c=011$};
\node[right=7pt] at (ABC) {$111$};
\end{tikzpicture}
\caption{The Fano labels. Every drawn line, including the circle,
contains three labels with sum zero. The five solid points form
$S=\{a,b,a+b,c,a+c\}$; the two emphasized lines are the only lines
entirely contained in $S$. The open points $b+c$ and $a+b+c=111$
index the two coloring classes of $R$. In the quotient indexed by $b+c$,
$b$ and $c$ receive the same color. In the other quotient $b$ and $a+c$
receive the same color.}\label{fig:fano}
\end{figure}
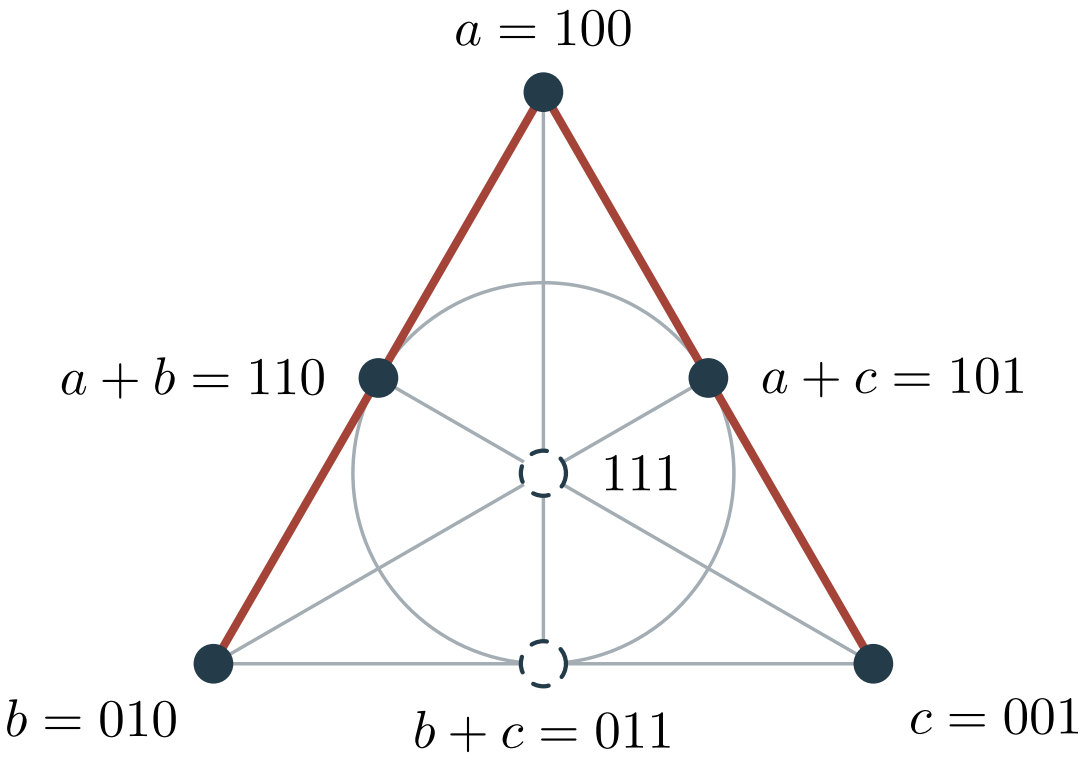

\begin{lemma}\label{lem:five-points}
Every five-element subset $S\subset\F_2^3\setminus\{0\}$ has, for a
suitable basis $a,b,c$, the form
\[
 S=\{a,b,a+b,c,a+c\}.
\]
Its only Fano lines are $\{a,b,a+b\}$ and $\{a,c,a+c\}$.
\end{lemma}
\begin{proof}
Let $w_1,w_2$ be the omitted points. Put $a=w_1+w_2$, choose
$b\notin\langle w_1,w_2\rangle$, and set $c=b+w_1$.
In a relation $\alpha a+\gamma b+\eta c=0$, comparison modulo
$\langle w_1,w_2\rangle$ gives $\gamma=\eta$, and independence of
$w_1,w_2$ then gives $\alpha=\eta=0$. Thus $a,b,c$ form a basis.
The two omitted points in this basis are $b+c$ and $a+b+c$.
Listing the remaining points and their pairwise sums gives the
assertion. Figure~\ref{fig:fano} shows the configuration.
\end{proof}

\begin{proposition}\label{prop:fano-alternatives}
Suppose $\dim K=3$. The following hold.
\begin{enumerate}
\item If $|E_0(G)|=2$, then $|S|=5$, $q(G-e)=1$ for each
      $e\in E_0(G)$, and every triangle has one of the two label
      types in Lemma~\ref{lem:five-points}. Both types occur.
\item If $|E_0(G)|=3$, then $|S|=4$. The three nontriangular edges
      are the star at a unique vertex $v$ of degree three, and
      $G-v$ is uniquely three-colorable.
\end{enumerate}
\end{proposition}
\begin{proof}
For the first assertion, Proposition~\ref{prop:unused-points} gives
$|S|=5$ and the uniqueness statements. No vertex can lie in no
triangle, since all its at least three incident edges would then be
nontriangular. Lemma~\ref{lem:five-points} gives the only two possible
triangle types. Vertices labeled $b$ and $c$ force both types to occur.

For the second assertion, Proposition~\ref{prop:unused-points} gives
$|S|=4$. Three labels form a line $\{a,b,a+b\}$; the fourth label
$c$ lies outside its span. This is the only Fano line contained in
$S$. Thus every vertex labeled $c$ belongs to no triangle and has
all its incident edges in $E_0(G)$. Minimum degree three forces it
to have degree three and to be incident with all three such edges.
There is exactly one such vertex, since two distinct vertices in a
simple graph cannot both be incident with three common edges.
Denote it by $v$.

The other three labels properly color $G-v$, since all remaining
edges lie in triangles. Its triangle matrix is obtained from $A$ by
removing the zero column at $v$, and hence has rank $n-3$ and nullity
$(n-1)-(n-3)=2$. The two coordinate functions of any three-coloring
form a basis of this kernel. Two such bases differ by an invertible
map of $\F_2^2$, hence by a color permutation. Therefore
$q(G-v)=1$.
\end{proof}

\begin{proposition}[The two-edge configuration]\label{rem:two-edge-endpoints}
Suppose $k=2$. With the labels of Lemma~\ref{lem:five-points}, put
\[
 X=\psi^{-1}(a),\qquad Y=\psi^{-1}(\{b,a+b\}),\qquad
 Z=\psi^{-1}(\{c,a+c\}).
\]
The graphs $R[Y]$ and $R[Z]$ are connected and bipartite. Both
nontriangular edges join $Y$ to $Z$. Relative to the two displayed
bipartitions, one joins matching sides and the other joins opposite
sides. In either coloring of $R$, adding the one properly colored
nontriangular edge joins the two components of the subgraph on the
colors different from the color of $X$. This edge is a bridge in that
bichromatic subgraph of $G-e$, where $e$ is the other edge. The graph
$G-X$ contains an odd cycle. Every odd cycle in $G-X$ contains both
nontriangular edges and every edge of $R[Y]\cup R[Z]$ lying in just
one triangle of $G$.
\end{proposition}
\begin{proof}
The missing points $b+c$ and $a+b+c$ are the two edge differences.
The first difference pairs $b$ with $c$ or $a+b$ with $a+c$.
The second pairs $b$ with $a+c$ or $a+b$ with $c$. Every edge of $R$
lies in one of the two triangle types, so $R$ has no edge from $Y$ to $Z$.
In the quotient by $\langle b+c\rangle$, give $X$ color 1 and give
$b,c$ color 2. Their translates by $a$ have color 3. Thus $R[Y]$ and
$R[Z]$ are bipartite. Every vertex lies in a triangle, as $k=2$ and $\delta(G)\ge3$. Consequently every component
of $R[Y]$ contains both of its labels. If it had two components,
interchanging colors 2 and 3 on one would give two different colors to
vertices with the same label. This contradicts Theorem~\ref{thm:correspondence}.
The same argument applies to $R[Z]$. In either quotient the one proper
edge between the parts therefore joins two connected components.

A two-coloring of $G-X$ would have to respect the bipartitions of both
connected parts. The two crossing edges impose opposite choices of their
relative orientation. Hence $G-X$ has an odd cycle, and deleting either
crossing edge makes it bipartite. Now let $f$ be an edge of $R[Y]$ in
a unique triangle, with third vertex in $X$. In a coloring of $G-f$ the
ends of $f$ have the same color. The indicator of the two colors different
from the third vertex's color belongs to $K$, by the single-triangle
argument of Lemma~\ref{lem:support}. It is zero on label $a$ and one on
both labels of $Y$. It takes the same value on the two labels of $Z$,
since they differ by $a$. This value must be one, since $R[Z]$ contains
an edge whose ends cannot both take the third vertex's color. Thus
$(G-X)-f$ uses only two colors. The argument for $f$ in $R[Z]$ follows
by exchanging the two parts.
\end{proof}

\begin{proposition}\label{prop:one-edge}
If $E_0(G)=\{uv\}$ and $H=G-uv$, then
\[
 |S|\in\{5,6\},\qquad q(H)=7-|S|\in\{1,2\}.
\]
If $q(H)=2$, then $\psi(u)=\psi(v)$. If $\psi(u)\ne\psi(v)$,
then $q(H)=1$ and the unique unused Fano point is
$\psi(u)+\psi(v)$.
\end{proposition}
\begin{proof}
Here $H=R$, so \eqref{eq:fano-colorings} applies. Criticality gives
$q(H)\ge1$, and thus $4\le|S|\le6$. If $|S|=4$, the argument
in Proposition~\ref{prop:fano-alternatives}(ii) produces a vertex
in no triangle with at least three incident nontriangular edges,
which is impossible. Hence $|S|$ is five or six.

If there are two coloring classes, let their unused points be
$w_1,w_2$. Both identify $u,v$, so
\[
 \psi(u)+\psi(v)\in\langle w_1\rangle\cap\langle w_2\rangle=\{0\}.
\]
If this sum is nonzero instead, the quotient kernel of every coloring
of $H$ must be generated by it. Hence there is exactly one coloring
class and the sum is its unused point.
\end{proof}

Theorem~\ref{thm:certificate-general} therefore applies to the
one-edge, two-coloring alternative. It is not necessary to assume
that alternative in the certificate itself.

There is also a restriction on the triangle types in the zero-edge and
unique-coloring one-edge branches. Let $L$ be the binary matrix with
columns indexed by $S$ and one row for each distinct Fano line occurring
as the labels of a triangle, with ones on that line. Then
\[
 \rank L=|S|-3.
\]
Indeed, a vector in $\ker L$ assigns a bit to each label. Pulling it back
by $\psi$ gives a vector in $K$. This map is injective because every
label in $S$ occurs, and surjective because each member of $K$ is a
linear functional of the evaluation labels. Thus the zero-edge branch
needs at least four independent line types. In the one-edge branch with
$q(R)=1$, precisely one point is missing. Of the four Fano lines avoiding
that point, at least three independent ones must occur. In particular a
construction using just the two lines of Figure~\ref{fig:fano} cannot
realize either branch.

\begin{proposition}\label{prop:zero-lines}
If $k=0$, exactly four Fano lines occur as triangle types. The three
omitted lines have no common point.
\end{proposition}
\begin{proof}
Here $R=G$, so $q(R)=0$ and all seven points occur by~\eqref{eq:fano-colorings}.
Fix a vertex $x$. Choose a boundary edge $xy$ of a nontriangular face at
$x$ by Lemma~\ref{lem:nontriangular-face}. Since $k=0$, the edge belongs
to exactly one triangle $xyz$. In a three-coloring of $G-xy$, the vertices
$x,y$ have the same color. As in Lemma~\ref{lem:support}, the indicator
of the two colors different from that of $z$ is a kernel vector. It is
therefore $\lambda\circ\psi$ for a nonzero linear functional $\lambda$,
with $\lambda(\psi(x))=1$. The three points of the line $\ker\lambda
\setminus\{0\}$ have monochromatic preimage. Any triangle of this type
would survive in $G-xy$, since $x$ lies outside its preimage. This is
impossible. Thus for every point $\psi(x)$ there is an omitted line
avoiding it. At most three lines are omitted by the rank bound above,
and any two Fano lines intersect. There must be exactly three omitted
lines, with empty intersection.
\end{proof}

\begin{figure}[htbp]
\centering
\begin{tikzpicture}[line cap=round,line join=round,
 point/.style={circle,fill=white,draw=ink,inner sep=2pt,font=\small},
 occurs/.style={draw=ink,line width=1.1pt},
 omitted/.style={draw=accent,dashed,line width=.85pt}]
\coordinate (A) at (90:2.65); \coordinate (B) at (210:2.65);
\coordinate (C) at (330:2.65); \coordinate (AB) at (150:1.325);
\coordinate (AC) at (30:1.325); \coordinate (BC) at (270:1.325);
\draw[omitted] (A)--(B)--(C)--cycle;
\draw[occurs] (A)--(BC) (B)--(AC) (C)--(AB) (0,0) circle[radius=1.325];
\foreach \place/\textlabel in {A/a,B/b,C/c,AB/{a+b},AC/{a+c},BC/{b+c}}
  \node[point] at (\place) {$\textlabel$};
\node[point] at (0,0) {$p$};
\end{tikzpicture}
\caption{Triangle types forced when $k=0$. Solid lines (the three medians
and the circle) represent types that occur. The dashed sides represent
the three omitted types. All seven points occur as vertex labels.}
\label{fig:zero-fano}
\end{figure}
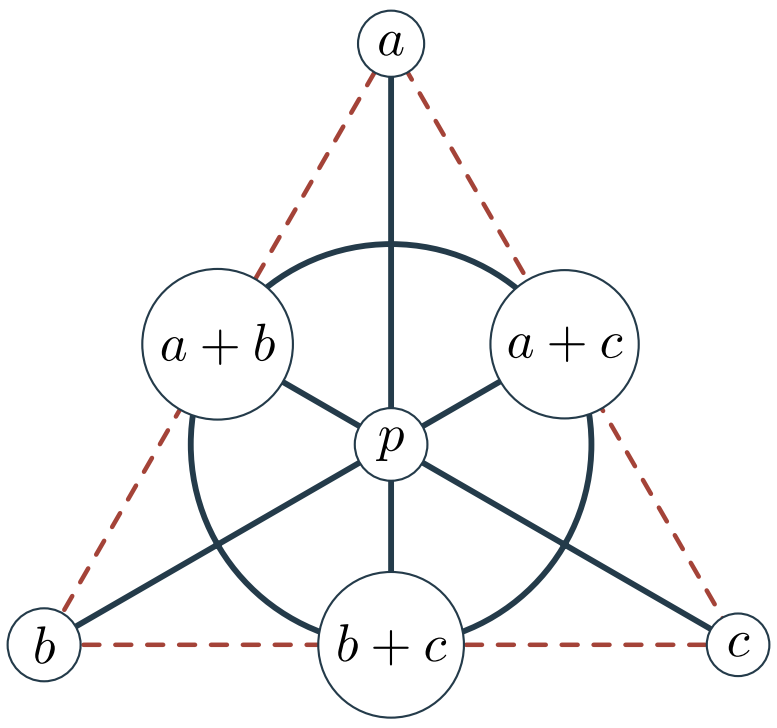

To see the configuration up to symmetry, take the pairwise intersections
of the three omitted lines. These are three noncollinear points and hence
form a basis $a,b,c$. The omitted lines are the sides of this triangle.
Writing $p=a+b+c$, the four realized lines are
\[
 \{a,b+c,p\},\quad \{b,a+c,p\},\quad \{c,a+b,p\},\quad
 \{a+b,a+c,b+c\}.
\]
Thus three of the four types share the label $p$. The fourth consists of
the three pairwise sums, one on each of the first three lines.
Figure~\ref{fig:zero-fano} shows this necessary configuration.

Table~\ref{tab:alternatives} collects the alternatives and the component counts.
Lemma~\ref{lem:structure} ensures that deleting at most two edges
leaves $R$ connected, and the three-edge case consists of $G-v$
and the isolated vertex $v$. The uniquely colorable graph $G-v$ is
connected, as follows also from Lemma~\ref{lem:kempe} below.

\begin{table}[htbp]
\caption{Necessary alternatives when $\dim K=3$, for either parity of
$n$. The named constructions in the last column have odd order.}
\label{tab:alternatives}
\centering\small
\begin{tabular}{@{}cccc>{\raggedright\arraybackslash}p{7.4cm}@{}}
\toprule
$|E_0(G)|$ & $|S|$ & $q(R)$ & $\kappa(R)$ & Additional conclusion\\
\midrule
0 & 7 & 0 & 1 & Exactly four triangle types occur (Proposition~\ref{prop:zero-lines}).\\[3pt]
1 & 6 & 1 & 1 & $G-e$ is uniquely three-colorable. At least three of the four available triangle types occur.\\[3pt]
1 & 5 & 2 & 1 & The ends of $e$ have the same label; realized by every $J_n$.\\[3pt]
2 & 5 & 2 & 1 & Each $G-e$ is uniquely three-colorable for $e\in E_0(G)$. Realized by $P_n$ for odd $n\ge9$.\\[3pt]
3 & 4 & 3 & 2 & $E_0(G)$ is a degree-three star at $v$; $G-v$ is uniquely three-colorable; realized by every $Q_n$.\\
\bottomrule
\end{tabular}
\end{table}

Equation~\eqref{eq:fano-colorings} and Propositions~\ref{prop:unused-points},
\ref{prop:fano-alternatives}, and~\ref{prop:one-edge} prove
Theorem~\ref{thm:main-fano}. We now give the odd-order realizations.

\subsection{A seven-vertex example with three nontriangular edges}
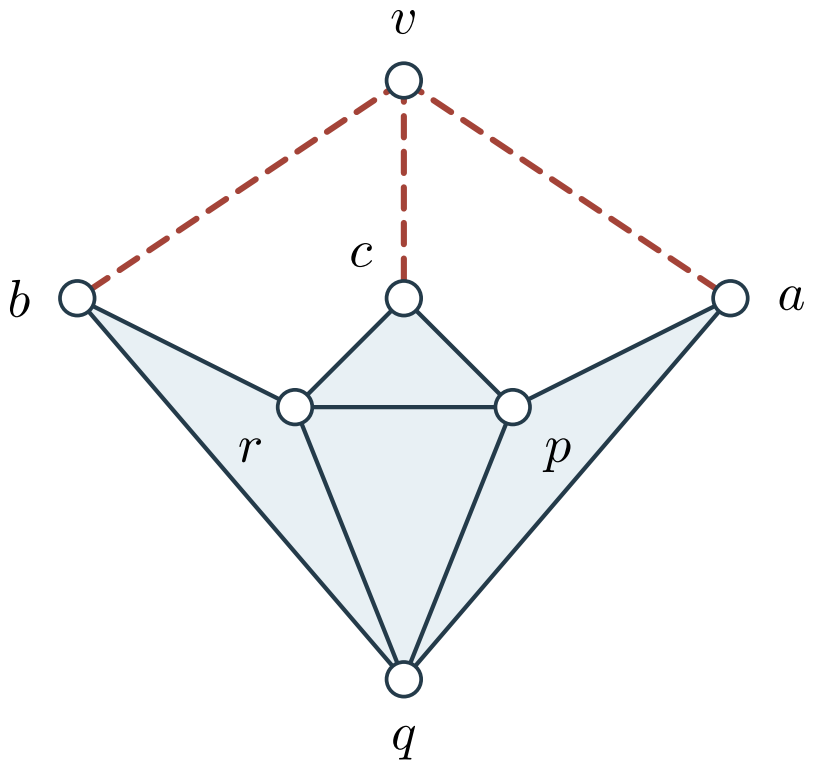
\begin{figure}[htbp]
\centering
\begin{tikzpicture}[scale=.72,line cap=round,line join=round,
 vertex/.style={circle,fill=white,draw=ink,line width=.7pt,inner sep=2.3pt},
 every node/.style={font=\small}]
\coordinate (v) at (0,3);
\coordinate (a) at (3,1);
\coordinate (b) at (-3,1);
\coordinate (c) at (0,1);
\coordinate (p) at (1,0);
\coordinate (r) at (-1,0);
\coordinate (q) at (0,-2.5);
\fill[softblue] (p)--(q)--(r)--cycle;
\fill[softblue] (a)--(p)--(q)--cycle;
\fill[softblue] (b)--(q)--(r)--cycle;
\fill[softblue] (c)--(r)--(p)--cycle;
\draw[ink,line width=.8pt] (p)--(q)--(r)--cycle
 (a)--(p) (a)--(q) (b)--(q) (b)--(r) (c)--(r) (c)--(p);
\draw[accent,line width=1.15pt,dash pattern=on 4pt off 2.7pt]
 (v)--(a) (v)--(b) (v)--(c);
\foreach \P in {v,a,b,c,p,q,r}{\node[vertex] at (\P) {};}
\node[above=5pt] at (v) {$v$};
\node[right=5pt] at (a) {$a$};
\node[left=5pt] at (b) {$b$};
\node[above left=3pt] at (c) {$c$};
\node[below right=3pt] at (p) {$p$};
\node[below left=3pt] at (r) {$r$};
\node[below=5pt] at (q) {$q$};
\end{tikzpicture}
\caption{A plane embedding of $Q=\mu(K_3)$.
The four shaded faces are its four triangles. The dashed edges
$va,vb,vc$ form $E_0(Q)$. Its three quadrilateral faces have
boundaries $vaqb$ (the outer face), $vbrc$, and $vcpa$.}
\label{fig:Q}
\end{figure}

Let $Q$ have
\begin{align*}
 V(Q)&=\{v,a,b,c,p,q,r\},\\
 E(Q)&=\{va,vb,vc,pq,qr,rp,ap,aq,bq,br,cr,cp\}.
\end{align*}
This is the Mycielskian of $K_3$ \cite{Mycielski1955}; the vertices
$a,b,c$ are the duplicates of $r,p,q$, respectively, and $v$ is the
new apex. Figure~\ref{fig:Q} gives a plane embedding.

\begin{proposition}\label{prop:Q}
The graph $Q$ is $4$-critical and planar, with seven vertices, twelve
edges, four triangles, and three nontriangular edges. It attains both
$|E_0(G)|\le3$ and $m\le(5n-11)/2$.
\end{proposition}
\begin{proof}
The embedding in Figure~\ref{fig:Q} has triangular faces
$pqr,apq,bqr,crp$ and quadrilateral faces $vaqb,vbrc,vcpa$.
Inspection of the edge list shows that these are all its triangles
and that $E_0(Q)=\{va,vb,vc\}$.

In a three-coloring, $p,q,r$ would have distinct colors. The colors
of $a,b,c$ would be forced to be those of $r,p,q$, respectively,
leaving no available color at $v$. The permutations
$(a\ b\ c)(p\ q\ r)$ and $(b\ c)(p\ q)$, fixing $v$, are
automorphisms. They act transitively on each of the three edge sets
\[
 \{va,vb,vc\},\quad \{pq,qr,rp\},\quad
 \{ap,aq,bq,br,cr,cp\}.
\]
It is therefore enough to color the graphs obtained by deleting
$va,pq,ap$. In vertex order $(v,a,b,c,p,q,r)$, such colorings are
\[
\begin{array}{c|c}
\text{deleted edge}&\text{color assignment}\\\hline
va&(1,1,2,3,2,3,1)\\
pq&(1,2,2,2,1,1,3)\\
ap&(1,2,2,3,2,3,1).
\end{array}
\]
The edge-deletion criterion proves criticality, and the claimed
counts follow from the embedding and edge list.
\end{proof}

The graph $Q$ provides the starting point for a family realizing the
three-edge alternative at every odd order.

\subsection{Extending the two-edge and three-edge examples}

The local graph inserted below is the fan $K_1\vee P_4$, with hub $w$
and rim path $uxyv$. Erey studies this fan in planar $4$-critical graphs
\cite[Section~8, Lemma~8.1]{Erey2021}. For comparison, the diamond
expansion in \cite[Introduction]{BorodinEtAl2014} operates on an edge
in two triangles, and the critical patch in \cite[Section~4]{BorodinEtAl2014}
replaces a degree-three vertex while preserving the triangle count.
Here the chosen edge lies in a single triangle. We use the fan to increase
both the order and the triangle count by two while preserving the edges
in no triangle.

\begin{lemma}\label{lem:facial-extension}
Let $G$ be a finite simple graph and let $uvw$ be the only triangle
containing $uv$. Form $G'$ by
deleting $uv$, introducing two new vertices $x,y$, and adding
\[
 ux,\quad xy,\quad yv,\quad wx,\quad wy.
\]
Restriction to $V(G)$ is an isomorphism $K(G')\to K(G)$ of the triangle
kernels. Its inverse extends $z$ by $z(x)=z(v)$ and $z(y)=z(u)$.
In corresponding bases the evaluation label set and $q(R)$ are preserved.
Moreover,
\[
 |V(G')|=|V(G)|+2,\qquad |E(G')|=|E(G)|+4,
 \qquad t(G')=t(G)+2,
\]
and, under the natural identification of surviving edges,
$E_0(G')=E_0(G)$. Each of $ux,xy,yv$ belongs to exactly one triangle,
so the operation can be repeated. If $G$ is $4$-critical, then so is $G'$.
If $uvw$ is facial in a plane embedding, the expansion yields a plane
embedding of $G'$.
\end{lemma}

\begin{proof}
The triangles $uwx,wxy,wyv$ replace $uvw$. Every other triangle is
unchanged, since $uv$ lies in exactly one old triangle and the neighbors
of $x$ and $y$ are prescribed. Adding the three new triangle equations
over $\F_2$ gives the old equation on $uvw$. Conversely the equations
on $uwx$ and $wyv$ force $z(x)=z(u)+z(w)=z(v)$ and
$z(y)=z(w)+z(v)=z(u)$, and these values satisfy the equation on $wxy$.
This proves the isomorphism. The two new evaluations duplicate old
labels, so Theorem~\ref{thm:correspondence} gives the assertion on $q(R)$.
Every new edge lies in one of the three triangles, and $uw,vw$ each
retain a triangle. This gives the counts and preserves $E_0$.

For the embedding assertion, replace the arc $uv$ by $uxyv$ and draw
$wx,wy$ inside the triangular face. For the criticality assertion,
assume $G$ is $4$-critical. In a hypothetical
three-coloring of $G'$, the vertices $u,x,y,v$ all avoid the color
of $w$. They alternate the other two colors along the path $uxyv$,
so $u$ and $v$ receive different colors. Restricting to the old
vertices would therefore color $G$, a contradiction.

For a surviving old edge $f$, take a three-coloring of $G-f$.
If $f\notin\{uw,vw\}$, normalize the colors of $u,v,w$ as $1,2,3$,
and give $x,y$ colors $2,1$. If $f=uw$, criticality permits the
normalization $c(u)=c(w)=1$, $c(v)=2$; use $c(x)=2$, $c(y)=3$.
If $f=vw$, normalize $c(u)=1$, $c(v)=c(w)=2$ and use
$c(x)=3$, $c(y)=1$. These assignments color $G'-f$.

To delete a new edge, start with a three-coloring of $G-uv$,
normalized so that $c(u)=c(v)=1$ and $c(w)=2$. The following choices
complete the required colorings:
\[
\begin{array}{c|ccccc}
 \text{deleted edge}&ux&xy&yv&wx&wy\\ \hline
 (c(x),c(y))&(1,3)&(3,3)&(3,1)&(2,3)&(3,2).
\end{array}
\]
Thus every edge deletion is three-colorable. The graph has no
isolated vertices, so it is $4$-critical.

\end{proof}

In dimension two one can see this isomorphism directly on the diamond
path of Corollary~\ref{cor:diamonds}. In the notation of the lemma, $uv$
cannot be the shared edge of a diamond, since it belongs to just one
triangle. Interchange $u,v$ if necessary so that $u$ is a tip in the
color class $X$. The old diamond has shared edge $vw$ and another tip
$u'$. After expansion, $y$ has the label of $u$, and $x$ has the label
of $v$. The triangles on $vw$ now have tips $y,u'$, and those on $wx$
have tips $u,y$. Thus the expansion subdivides the auxiliary path edge
$uu'$ by $y$ and attaches the leaf $x$ at $w$ in the tree on the other
two color classes.

\begin{proposition}\label{prop:two-edge-family}
For every odd $n\ge9$, there is a $4$-critical plane graph $P_n$ with
$t=n-3$, $m=2n-2$ and exactly two nontriangular edges. Deleting either
of these edges leaves a uniquely three-colorable graph. Nine is the least
odd order at which the two-edge alternative occurs.
\end{proposition}
\begin{proof}
We first exclude $n=7$. Use the partition $X,Y,Z$ from
Proposition~\ref{rem:two-edge-endpoints}. Each vertex lies in a triangle,
and each triangle uses one vertex of $X$ and an edge of $Y$ or $Z$.
Write $Y,Z$ for the corresponding induced parts of $R$. Each has at least
two vertices. If $|X|=1$, every vertex in $Y\cup Z$ is adjacent to the
unique vertex of $X$. Both edges between $Y$ and $Z$ would then lie in
triangles. Thus $|X|\ge2$. At order seven we may exchange $Y,Z$ so that
$|Y|=2$. Its two vertices $y,y'$ are adjacent and have the same nonempty
neighborhood $U$ in $X$, since every edge of $R$ lies in a triangle.
As $R$ is connected, some $x\in U$ also meets $Z$. A triangle containing
such an edge joins $x$ to at least two vertices of $Z$.

If $|Z|=2$, every edge from $Y$ to $Z$ has the common neighbor $x$.
The remaining possibility is $|Z|=3$ and $|X|=2$. If $U=X$, every
vertex of $Z$ again shares a neighbor with both vertices of $Y$.
Thus $U=\{x\}$, and $y,y'$ each have degree two in $R$. Minimum
degree three in $G$ forces each to meet a nontriangular edge. Both edges
must end at the sole possible vertex of $Z$ outside $N(x)$. Their common
end forms a triangle with $yy'$, a contradiction.

Define $P_9$ on $\{0,\ldots,8\}$ by the following oriented facial cycles,
with edges given by consecutive digits, including the last and first:
\[
 037,\quad074,\quad048,\quad471,\quad285,\quad268,\qquad
 8415,\quad3086,\quad173625.
\]
These cycles describe a sphere embedding. Each edge is traversed once in
each direction, the faces turn cyclically around each vertex, and
$9-16+9=2$. The six facial triples are all the triangles, and the only
edges outside them are $15$ and $36$, drawn dashed in Figure~\ref{fig:P9}.

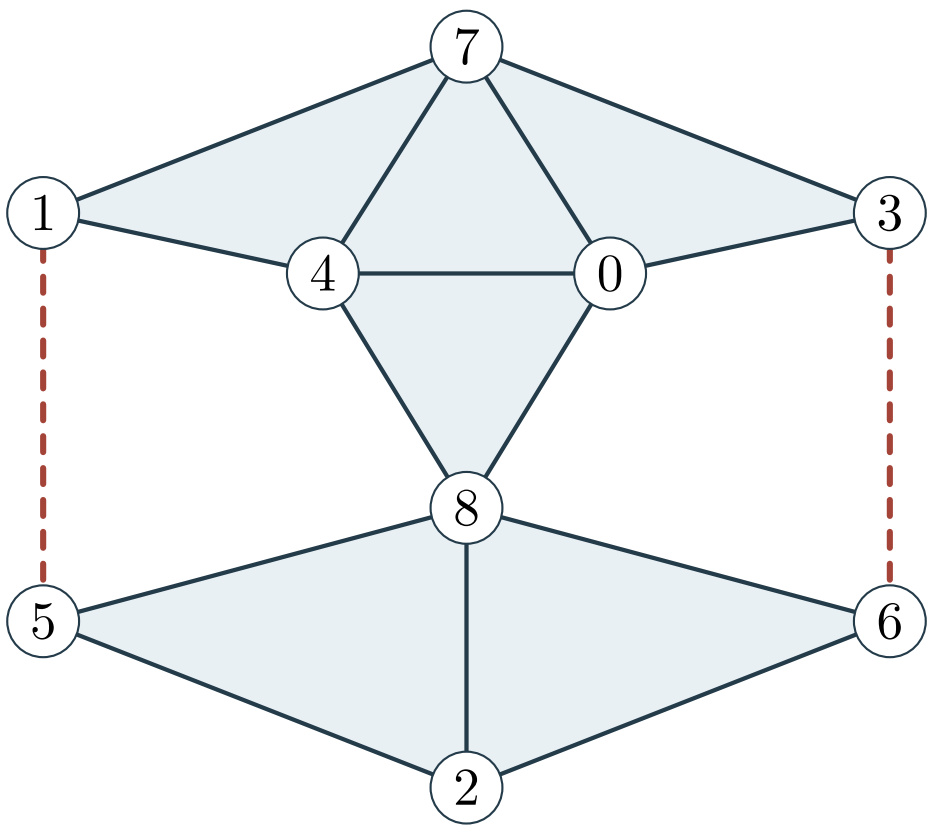
\begin{figure}[htbp]
\centering
\begin{tikzpicture}[line cap=round,line join=round,
 vertex/.style={circle,draw=ink,fill=white,inner sep=1.9pt,font=\small}]
\coordinate (v1) at (-2.8,1.35); \coordinate (v7) at (0,2.45);
\coordinate (v3) at (2.8,1.35);  \coordinate (v6) at (2.8,-1.35);
\coordinate (v2) at (0,-2.45);   \coordinate (v5) at (-2.8,-1.35);
\coordinate (v4) at (-.95,.95);  \coordinate (v0) at (.95,.95);
\coordinate (v8) at (0,-.6);
\foreach \a/\b/\c in {0/3/7,0/7/4,0/4/8,4/7/1,2/8/5,2/6/8}
  \fill[softblue] (v\a)--(v\b)--(v\c)--cycle;
\foreach \a/\b in {0/3,0/4,0/7,0/8,1/4,1/7,2/5,2/6,2/8,3/7,4/7,4/8,5/8,6/8}
  \draw[ink,line width=.8pt] (v\a)--(v\b);
\draw[accent,line width=1.15pt,dashed] (v1)--(v5) (v3)--(v6);
\foreach \i in {0,...,8} \node[vertex] at (v\i) {$\i$};
\end{tikzpicture}
\caption{The seed $P_9$ with outer boundary $173625$. The six shaded
faces are its triangles. The dashed edges $15$ and $36$ lie in none.}
\label{fig:P9}
\end{figure}

In any three-coloring, the triangles $037,074,048,471$ force vertices
$7,8$ to have the same color and vertices $1,3$ to have the two other
colors. The triangles $285,268$ force vertices $5,6$ to have the same
color, different from that of $8$. Thus $15$ or $36$ is monochromatic.
For criticality the following words give a proper coloring after each
edge deletion. The digits give the colors in vertex order $0,\ldots,8$.
\[
\begin{array}{cc@{\qquad}cc@{\qquad}cc@{\qquad}cc}
 e&\text{word}&e&\text{word}&e&\text{word}&e&\text{word}\\ \hline
 03&000011122&14&011110022&26&000111022&47&012120021\\
 04&012100021&15&001110022&28&002111022&48&000112221\\
 07&021110002&17&021110022&36&000111122&58&001112022\\
 08&001112220&25&001111022&37&000211122&68&000111222
\end{array}
\]
Apply Lemma~\ref{lem:facial-extension} at $03$ in $037$, and then at a
new rim edge at each step. This preserves both exceptional edges and
adds two vertices, two triangles and four edges. The uniqueness assertion
follows from Proposition~\ref{prop:unused-points}.
\end{proof}

\begin{proposition}
\label{prop:three-edge-family}
For every odd $n\ge7$, there is a $4$-critical planar graph $Q_n$
with
\[
 |V(Q_n)|=n,\qquad |E(Q_n)|=2n-2,\qquad t(Q_n)=n-3,
 \qquad |E_0(Q_n)|=3.
\]
The three nontriangular edges form the star of a degree-three
vertex $v_0$. Moreover, $Q_n-v_0$ is connected and uniquely
three-colorable, $R_n=Q_n-E_0(Q_n)$ has exactly two components and
$q(R_n)=3$, and $\beta(Q_n)=n-7$. With the cycle-rank notation of
Theorem~\ref{thm:unique-edges}, $C(Q_n-v_0)=0$.
\end{proposition}

\begin{proof}
Begin with $Q_7=Q$, and call its triangle-free vertex $v_0$. Apply Lemma~\ref{lem:facial-extension} first
to the edge $ap$ of the triangle $apq$, and then repeatedly to a
new rim edge supplied by that lemma. Each step adds two vertices,
four edges, and two triangles while preserving $E_0(Q)=\{v_0a,v_0b,v_0c\}$.
The vertex $v_0$ lies in no triangle, so the operation never changes
its degree or its incident edges. The stated counts follow by
induction. The unique coloring of $Q-v_0$ extends uniquely across
each inserted fan: the three old triangle vertices have distinct
colors, and the two new colors are forced. Conversely, every
coloring of the expanded graph restricts to one of the previous
graph, as in the proof of Lemma~\ref{lem:facial-extension}.
Thus $Q_n-v_0$ remains connected and uniquely three-colorable.
Deleting $E_0(Q_n)$ leaves this component and the isolated vertex
$v_0$, proving the assertions about $R_n$. The face identity
$2m=4n-8+t-\beta$ gives $\beta(Q_n)=n-7$. The cycle-rank
identity in Theorem~\ref{thm:unique-edges} then gives $C(Q_n-v_0)=0$.
\end{proof}

Together with $J_n$, the families $P_n$ and $Q_n$ and the exclusion of
order seven in Proposition~\ref{prop:two-edge-family} complete the proof
of Theorem~\ref{thm:main}.
All three families attain the component bound at $d=3$. For $J_n$ and $P_n$, one has
$c=1$ and $q(R)=2$; for $Q_n$, one has $c=2$ and $q(R)=3$.

Table~\ref{tab:families} compares the three constructions. In particular,
$P_n$ and $Q_n$ have the same edge count and face excess but different
numbers of nontriangular edges and coloring classes.
\begin{table}[htbp]
\centering\small
\caption{The three extremal families. In each row $n$ is odd, $t=n-3$,
and $C=0$ for the graph $H$ indicated. Here $e\in E_0(G)$ and $v$ is
the center of the three-edge star in $Q_n$.}
\label{tab:families}
\begin{tabular}{@{}lcccccccc@{}}
\toprule
Family & Orders & $m$ & $|E_0|$ & $\kappa(R)$ & $q(R)$ & $H$ & $q(H)$ & $\beta$\\
\midrule
$J_n$ & $n\ge7$ & $2n-3$ & 1 & 1 & 2 & $G-e$ & 2 & $n-5$\\
$P_n$ & $n\ge9$ & $2n-2$ & 2 & 1 & 2 & $G-e$ & 1 & $n-7$\\
$Q_n$ & $n\ge7$ & $2n-2$ & 3 & 2 & 3 & $G-v$ & 1 & $n-7$\\
\bottomrule
\end{tabular}
\end{table}

\section{Edge counts and equality structure}\label{sec:edge-counts}

Throughout this section, $G$ is a $4$-critical plane graph of odd order
$n\geq 7$, with $m=|E(G)|$. The face excess $\beta(G)$ satisfies
\eqref{eq:euler}. The coloring alternatives at triangle equality yield
exact identities, rather than only inequalities, for the edge count.

\subsection{Bichromatic components}

Fix a proper three-coloring of a graph $H$.  For $1\leq i<j\leq 3$, let
$H_{ij}$ be the subgraph induced by the vertices of colors $i$ and $j$;
its isolated vertices are retained.  Write $\kappa(J)$ for the number
of connected components of $J$, and put
\[
 C(H)=\sum_{1\leq i<j\leq 3}
 \bigl(|E(H_{ij})|-|V(H_{ij})|+\kappa(H_{ij})\bigr).
\]
Each summand is a cycle rank and is therefore nonnegative.  The notation
refers to the fixed coloring; independence from that choice will follow
from the identities below in the cases where it is needed.  If
$N=|V(H)|$ and $M=|E(H)|$, then each edge occurs in one bichromatic
subgraph and each vertex in two.  Consequently,
\begin{equation}\label{eq:cycle-rank}
 C(H)=M-2N+\sum_{i<j}\kappa(H_{ij}).
\end{equation}
A Kempe interchange swaps two colors on a connected component of the
corresponding bichromatic subgraph and preserves properness.

\begin{lemma}\label{lem:kempe}
If $H$ contains a triangle and is uniquely three-colorable, then every
$H_{ij}$ is connected.  In particular,
\begin{equation}\label{eq:unique-cycle-rank}
 M=2N-3+C(H)\geq 2N-3.
\end{equation}
\end{lemma}
\begin{proof}
Fix a triangle.  For each pair $i,j$, its vertices of those colors lie
in one component of $H_{ij}$.  A Kempe interchange on any other
component would change the coloring while fixing the triangle.  The
result could not differ from the original coloring by a global color
permutation, because the fixed triangle determines that permutation.
Uniqueness therefore implies connectivity.  Apply~\eqref{eq:cycle-rank}.
\end{proof}

This is the standard necessary bichromatic-connectivity condition for
unique colorability; see Harary, Hedetniemi, and
Robinson~\cite{HararyHedetniemiRobinson1969}.  We include the proof to
make the ensuing exact identities self-contained.

\begin{proposition}\label{prop:two-colorings}
Suppose $t(G)=n-3$, $E_0(G)=\{e\}$, and $H=G-e$ has two coloring
classes.  For a suitable naming of the colors in either class,
\[
 \kappa(H_{12})=\kappa(H_{13})=1,
 \qquad \kappa(H_{23})=2.
\]
Writing $C=C(H)$, we have
\begin{equation}\label{eq:two-coloring-edges}
 m=2n-3+C,\qquad \beta(G)+2C=n-5.
\end{equation}
In particular,
\[
 0\leq C\leq\frac{n-5}{2},\qquad
 2n-3\leq m\leq\frac{5n-11}{2}.
\]
\end{proposition}
\begin{proof}
By Proposition~\ref{prop:one-edge} and Lemma~\ref{lem:five-points},
choose a basis such that
$S=\{a,b,a+b,c,a+c\}$, and set
\[
 X=\psi^{-1}(a),\quad
 Y=\psi^{-1}(\{b,a+b\}),\quad
 Z=\psi^{-1}(\{c,a+c\}).
\]
Every vertex lies in a triangle: a vertex in no triangle would have
at least three incident nontriangular edges.  The two triangle types
are $\{a,b,a+b\}$ and $\{a,c,a+c\}$, and both occur.  All edges of
$H$ belong to triangles.  Thus $X$ is independent, $H[Y]$ and $H[Z]$
are bipartite, and there are no edges between $Y$ and $Z$.

Color $X$ with color $1$, the labels $b,c$ with color $2$, and the
labels $a+b,a+c$ with color $3$.  Swapping colors $2$ and $3$
throughout $Z$ gives a second coloring.  These colorings agree on a
triangle of the first type and differ on one of the second type, so
they are inequivalent and exhaust the two classes.  In particular,
every label class is monochromatic in every coloring of $H$.

Now $H_{23}=H[Y]\cup H[Z]$.  Every vertex of $Y$ belongs to a
triangle of the first type, so every component of $H[Y]$ contains
both labels $b,a+b$.  If $H[Y]$ had two components, a Kempe
interchange on just one would make each label class nonmonochromatic,
a contradiction.  The same argument applies to $H[Z]$.  Both are
nonempty, giving $\kappa(H_{23})=2$.

Every vertex of color $2$ has a neighbor in $X$, because it belongs
to a triangle.  Hence every component of $H_{12}$ meets $X$.  If
there were two such components, a Kempe interchange on just one
would make $X$ nonmonochromatic.  Thus $H_{12}$ is connected;
the same argument proves that $H_{13}$ is connected.  It applies
also to the second coloring.

In~\eqref{eq:cycle-rank}, substitute $M=m-1$, $N=n$, and the
component sum $4$, obtaining $C=m-2n+3$.  At triangle equality,
\eqref{eq:euler} reads $2m=5n-11-\beta(G)$, which gives the other
identity.  The inequalities follow from $C,\beta(G)\geq 0$.
\end{proof}

\subsection{The uniquely colorable alternatives}

\begin{theorem}\label{thm:unique-edges}
Suppose $t(G)=n-3$ and one of the following holds:
\begin{enumerate}
\item $E_0(G)=\{e\}$ and $q(G-e)=1$;
\item $|E_0(G)|=2$;
\item $|E_0(G)|=3$.
\end{enumerate}
In the first two cases let $H=G-e$, choosing any $e\in E_0(G)$ in
the second.  In the third, let $H=G-v$, where $v$ is the
 degree-three vertex in Proposition~\ref{prop:fano-alternatives}.
Then $H$ is uniquely three-colorable, and, with $C=C(H)$,
\begin{equation}\label{eq:unique-edges}
 m=2n-2+C,\qquad \beta(G)+2C=n-7.
\end{equation}
Consequently,
\[
 2n-2\leq m\leq\frac{5n-11}{2},\qquad
 0\leq C\leq\frac{n-7}{2},\qquad
 0\leq\beta(G)\leq n-7.
\]
\end{theorem}
\begin{proof}
Uniqueness is assumed in the first case and follows from
Proposition~\ref{prop:fano-alternatives} in the others.  All triangles
survive the specified deletion, so Lemma~\ref{lem:kempe} applies.
In the first two cases $N=n$ and $M=m-1$, giving
$m-1=2n-3+C$.  In the third, $N=n-1$ and $M=m-3$, giving
$m-3=2(n-1)-3+C$.  Both simplify to the first identity
in~\eqref{eq:unique-edges}.  Substitution in~\eqref{eq:euler}
gives the second, and nonnegativity yields the bounds.
\end{proof}

The family $J_n$ in Proposition~\ref{prop:sharp-family} attains $C=0$
in~\eqref{eq:two-coloring-edges} at every odd order $n\geq 7$.
The family $Q_n$ in Proposition~\ref{prop:three-edge-family} attains
$C=0$ and $\beta=n-7$ in~\eqref{eq:unique-edges} at every such order.
Thus the lower edge bound and upper face-excess bound in that theorem
are sharp at every odd order. The graphs $P_n$ realize the two-edge branch
of the same identity with $C=0$ and $\beta=n-7$ for odd $n\ge9$. These examples do not assert
attainability of every nonnegative solution of the identities.

The embedding gives a further test for positive cycle rank. Let $D$ be
induced in the plane dual by all triangular faces, and put $b=\kappa(D)$
and $h=|E(D)|-|V(D)|+b$. Counting the three sides of each triangle counts
each edge of $G-E_0(G)$ once and each edge of $D$ once more. Thus
$|E(D)|=3t-m+k$ and $h=b+2t-m+k$. At $t=n-3$ the identities above give
\[
 b-h=C+\begin{cases}
 2 & k=1,\ q(R)=2,\\
 3 & k=1,\ q(R)=1,\\
 2 & k=2,\\
 1 & k=3.
 \end{cases}
\]
In particular, positive $C$ requires at least three, four, three, or two
edge-connected groups of triangular faces in the four respective cases.
This tests a proposed embedding using only adjacency of its triangular faces.

\begin{corollary}[Propagation of equality parameters]\label{cor:propagation}
If a row of Table~\ref{tab:alternatives} occurs at odd order $n$, it occurs
at every odd order $n+2j$, $j\ge0$. In the branches with a cycle-rank
identity, the same value of $C$ occurs throughout, with face excess
$\beta(G)+2j$.
\end{corollary}
\begin{proof}
There are both triangular and nontriangular faces, by $t=n-3>0$
and Lemma~\ref{lem:nontriangular-face}. Connectedness of the dual gives
an edge $uv$ incident with faces of both types. Apply
Lemma~\ref{lem:facial-extension} with $w$ the third vertex of the
triangular face. The lemma preserves $k$, the kernel and the label set,
and hence $q(R)$. It adds two vertices, two triangles and four edges.
The identities above preserve $C$,
and~\eqref{eq:euler} increases $\beta$ by two. Iteration proves the claim.
\end{proof}

\subsection{Equality in the upper edge bound}

\begin{proposition}\label{prop:edge-equality}
Every $4$-critical plane graph of odd order $n\geq 7$ satisfies
\[
 m\leq\frac{5n-11}{2}.
\]
Equality holds if and only if $t(G)=n-3$ and $\beta(G)=0$.
In that event, all nontriangular faces are quadrilaterals, and their
number is $F_4=(n-1)/2$.  Let $g$ count the quadrilateral faces
whose every boundary edge has a triangular face on its other side,
and put $k=|E_0(G)|$.  Then
\begin{equation}\label{eq:good-quadrilaterals}
 g=
 \begin{cases}
 F_4, & k=0,\\
 F_4-2, & k=1,\\
 F_4-4+\eta,\quad \eta\in\{0,1\}, & k=2,\\
 F_4-3, & k=3,
 \end{cases}
\end{equation}
where, for $k=2$, $\eta=1$ precisely when the two nontriangular
edges share a face.  In particular,
\[
 g\geq\max\left\{0,\frac{n-9}{2}\right\}.
\]
\end{proposition}
\begin{proof}
The upper bound and its equality characterization follow directly
from~\eqref{eq:euler}, the triangle bound $t(G)\leq n-3$, and
$\beta(G)\geq0$.  At equality, Euler's formula gives
\[
 f=m-n+2=\frac{3n-7}{2},\qquad
 f-t=\frac{n-1}{2}.
\]
Since $\beta=0$, all these $f-t$ faces are quadrilaterals.

A quadrilateral fails to be counted by $g$ exactly when its boundary
contains an edge of $E_0(G)$.  Each such edge has two distinct
incident faces, because $G$ has no bridge.  This proves the cases
$k=0$ and $k=1$.  For $k=2$, inclusion--exclusion gives $4-\eta$
faces meeting the two edges, where $\eta$ counts their common
incident faces.  They cannot share both incident faces: the two
dual edges would then form a $2$-cycle, giving a two-edge cut in
$G$, contrary to the three-edge-connectivity in
Lemma~\ref{lem:structure}.  Hence $\eta\in\{0,1\}$.

For $k=3$, Proposition~\ref{prop:fano-alternatives} makes the three
edges the star at a degree-three vertex $v$.  The faces meeting
them are exactly the three faces incident with $v$.  These are
distinct because every facial boundary is a cycle.  Thus exactly
three quadrilaterals fail to be counted.  This proves
\eqref{eq:good-quadrilaterals}; its weakest case and $g\geq0$
give the uniform lower bound.
\end{proof}

The numerical edge bound should be distinguished from this equality
structure.  Koester~\cite{Koester1991} proved
$2m\leq5n-10$ for $G\ne K_4$.  Dvo\v{r}\'ak and
Norin~\cite{DvorakNorin2025} give another proof of this bound
using their sparsity theorem and plane coloring--flow
duality~\cite{Tutte1954}.  Its odd-order rounding is precisely
the bound above.  For completeness, the dual
$G^*$ has no nowhere-zero $3$-flow, whereas contracting any edge
gives the dual of a three-colorable edge deletion.  Further
contractions preserve the existence of such a flow, so $G^*$ is
$3$-flow-critical. Here contractions are taken in the multigraph
sense, retaining any loops and parallel edges that arise.

The exceptional graphs $K_2$ and $K_4$ in the sparsity theorem do
not arise.  A plane embedding of $K_2$ has one face; its plane dual
is a one-vertex graph with a loop, and hence cannot be the simple
$4$-critical graph $G$.  The graph $K_4$ is self-dual, and is
excluded by $n\geq7$.  The theorem therefore gives
\[
 m=|E(G^*)|\geq\frac53|V(G^*)|
   =\frac53(m-n+2),
\]
or $2m\leq5n-10$.  Since $n$ is odd and $2m$ is even, this implies
$2m\leq5n-11$.  Proposition~\ref{prop:edge-equality} adds the
triangle, face, and nontriangular-edge structure forced by equality;
it makes no claim that the edge bound is attained at every odd order.

\section{Further questions}\label{sec:questions}
Theorem~\ref{thm:main} determines the maximum number of triangles
at every odd order $n\ge7$. The general kernel correspondence and its
component refinement explain the small number of nontriangular edges
at equality. Several structural questions remain beyond these results.

First, Table~\ref{tab:alternatives} gives necessary alternatives,
rather than a classification of all extremal graphs. The family
$J_n$ realizes the one-edge, two-coloring alternative, and $Q_n$
realizes the three-edge alternative, at every odd order $n\ge7$.
Proposition~\ref{prop:two-edge-family} realizes the two-edge alternative
precisely at the odd orders $n\ge9$. Can an extremal graph have every
edge in a triangle? Can it have a single nontriangular edge $e$ for which
$G-e$ is uniquely three-colorable? The restrictions on realized Fano
lines in Section~\ref{sec:fano} apply to these two open questions.

Second, all three families in Table~\ref{tab:families} have $C=0$.
Does any odd-order triangle-extremal graph realize $C>0$ in one of the
coloring branches of Section~\ref{sec:edge-counts}? Corollary~\ref{cor:propagation} shows that for each realizable cycle rank
and branch there is a least odd order, after which every odd order occurs.
It remains to determine these least orders and which pairs occur
in the identity $\beta+2C=n-7$ for the uniquely colorable alternatives.
These identities constrain possible examples without providing an
existence theorem for every nonnegative solution. Likewise, the
incidence certificate in Theorem~\ref{thm:certificate-general} is
not asserted to be sufficient for criticality.

Third, the counting bound in Theorem~\ref{thm:component-bound}
distinguishes the effects of connected triangular pieces and isolated
vertices. We characterized equality in the weaker bound $3^{d-2}$.
A structural characterization of equality in the component-sensitive
bound $2^{d-c-1}3^{c-1}$ for larger $d$ would further clarify the
possible label configurations and the strength of the logarithmic
triangle bounds.

Finally, equality in the known upper edge bound forces every
nontriangular face to be a quadrilateral.
Proposition~\ref{prop:edge-equality} gives exact local face counts in
terms of the nontriangular edges. Those counts do not alone supply
a reduction preserving criticality, which would be needed for a
structural classification. Maximizing triangles and maximizing edges
are different problems: $J_n$ proves sharpness of the triangle bound,
not of the edge bound at each order. The present arguments do not
determine the exact maximum number of edges, or resolve the question
posed by Yao and Zhou \cite{YaoZhou2017} concerning its parity.
\section*{AI Declaration}

We used ChatGPT to assist with the exploration of proof strategies and the preparation of this manuscript.  
\clearpage
\providecommand{\bysame}{\leavevmode\hbox to3em{\hrulefill}\thinspace}
\providecommand{\MR}{\relax\ifhmode\unskip\space\fi MR }

\providecommand{\MRhref}[2]{%
  \href{http://www.ams.org/mathscinet-getitem?mr=#1}{#2}
}
\providecommand{\href}[2]{#2}

\end{document}